\documentclass[11pt,a4paper]{article}
\usepackage[T1]{fontenc}
\usepackage{lmodern}
\usepackage[margin=25mm]{geometry}
\usepackage{amsmath,amssymb,amsthm,mathtools}
\usepackage{booktabs,array,enumitem}
\usepackage{xcolor}
\usepackage[unicode,colorlinks=true,linkcolor=blue!45!black,citecolor=blue!45!black,urlcolor=blue!45!black]{hyperref}
\hypersetup{pdftitle={A Simplified Proof of Density Elimination for Involutive Uninorm Logic},pdfauthor={SanMin Wang}}
\newtheorem{theorem}{Theorem}[section]
\newtheorem{lemma}[theorem]{Lemma}
\newtheorem{proposition}[theorem]{Proposition}
\newtheorem{corollary}[theorem]{Corollary}
\theoremstyle{definition}
\newtheorem{definition}[theorem]{Definition}
\newtheorem{example}[theorem]{Example}
\theoremstyle{remark}
\newtheorem{remark}[theorem]{Remark}
\newcommand{\GIUL}{\mathsf{GIUL}}
\newcommand{\Om}{\mathsf{GIUL}_{\Omega}^{\mathrm{s}}}
\newcommand{\ECs}{\mathrm{EC}_{\Omega}^{\mathrm{s}}}
\newcommand{\Par}{\operatorname{Par}}
\newcommand{\supp}{\operatorname{supp}}
\newcommand{\Var}{\operatorname{Var}}
\numberwithin{equation}{section}
\setlist{itemsep=2pt,topsep=4pt}
\allowdisplaybreaks
\title{A Simplified Proof of Density Elimination\\for Involutive Uninorm Logic}
\author{SanMin Wang\\[3pt]
\small Faculty of Science, Zhejiang Sci-Tech University\\
\small Hangzhou 310018, China}
\date{}
\begin{document}
\maketitle
\begin{abstract}
We give a new proof of strong density admissibility for the multiple-conclusion hypersequent calculus of involutive uninorm logic. The central step is a separation theorem for contraction residues. The induction uses the sum of the depths of the selected sources and the number of their active occurrences in the complete inputs. Replacing selected sources by a common lower source decreases the first coordinate even when only one selected source is replaced. Once all active lower-source occurrences have been eliminated, the surviving selected-source occurrences in each bad closed unit trace injectively to the unselected occurrences of one input copy. This decreases the second coordinate without bounding the total number of copies. The separation argument treats shared and private sources in a single induction. A graph interpretation of the local density transformation handles communication and recovers the full strong-density conclusion. We then derive strong standard completeness for arbitrary theories in a countable language. The strong density theorem, density elimination, and strong standard completeness have been verified in Lean~4.
\end{abstract}

\section{Introduction}\label{sec:intro}

Density elimination connects the proof theory of semilinear substructural logics with their standard algebraic semantics. For uninorm logics, a standard algebra has the real unit interval as its lattice reduct, while its monoidal identity need not be the greatest element. Metcalfe and Montagna developed hypersequent calculi and a density-based route to standard completeness for this setting~\cite{MM2007}. Subsequent work supplied substitution methods for density elimination~\cite{CM2008} and clarified the relation between theorem density, densification, and embeddings of chains~\cite{MT2017,GH2022}.

Involutive uninorm logic (IUL) has an involutive negation determined by a distinguished constant. We work with its commutative, multiple-conclusion hypersequent calculus $\GIUL$. The strong density theorem stated below is the $\GIUL$ case of Wang's~\cite[Theorem~1]{Wang2019}. Two ingredients of that paper are retained: the preparation by labelled occurrences, and the local density image of a minimal closed unit~\cite[Definitions~19--20]{Wang2019}. In particular, the number of succedent copies of $t$ in that image is already the number of labels minus the number of components plus one. Identifying this integer with a graph's cycle rank gives a direct proof for COM, both when its two output components are connected and when they are separated.

The new step is Theorem~\ref{sep:main}. In place of the single-branch and multiple-branch constructions in~\cite[Sections~7--8]{Wang2019}, it uses one induction for source antichains of every size. A related proof for the ordered, single-conclusion calculus of weakly commutative pseudo-uninorm logic already uses coherent copies and separates sources by induction on antichain cardinality and occurrence count~\cite[Appendix~C]{Wang2026Pseudo}. Here the first coordinate is the sum of the depths of the selected sources. It decreases even when one source is replaced by a lower source and the antichain retains its cardinality. This decrease permits a recursive call for each chosen lower source. Each return removes that source from the finite set of active bad source types. Once all active lower sources have been eliminated, the surviving selected-source occurrences can be counted in each closed unit.

On the algebraic side, Galatos and Hor\v{c}\'ik obtain densification results for commutative residuated chains and apply them to uninorm logic~\cite{GH2022}. Jenei proves finite strong and then strong standard completeness for the fixed-point extension of IUL, which imposes $t=f$~\cite{Jenei2023,Jenei2025}. For ordinary IUL without that equation, the full bounded standard embedding and strong standard completeness for arbitrary theories in a countable language are also stated in~\cite[Corollaries~9.5--9.6]{Wang2026Cyclic}, by an algebraic construction. Section~\ref{sec:semantics} reaches the same conclusions from the syntactic density theorem proved here.

The rule to be eliminated is
\[
 \frac{G\mid\Gamma,p\Rightarrow\Delta\mid\Pi\Rightarrow p,\Sigma}
      {G\mid\Gamma,\Pi\Rightarrow\Delta,\Sigma},
 \qquad p\notin\Var(G,\Gamma,\Delta,\Pi,\Sigma).
\]
We prove the following stronger admissibility statement, which allows every left occurrence of the characteristic variable to be paired with every right occurrence.

\begin{theorem}[Strong density]\label{thm:strong-intro}
Suppose that $p$ does not occur in any displayed ordinary context and $n,m\ge1$. Put
\begin{align}
G_0&=G'\mid\{\Gamma_a,p\Rightarrow\Delta_a\}_{a=1}^{n}
         \mid\{\Pi_b\Rightarrow p,\Sigma_b\}_{b=1}^{m},\label{eq:G0}\\
D_0(G_0)&=G'\mid\{\Gamma_a,\Pi_b\Rightarrow\Delta_a,\Sigma_b\}_{a,b}.
\label{eq:D0}
\end{align}
If $\GIUL\vdash G_0$, then $\GIUL\vdash D_0(G_0)$.
\end{theorem}

The difficulty is external contraction. Expanding a contraction leaves additional component occurrences whose labels need not agree with those of the retained component. Moreover, characteristic-variable occurrences introduced in bound-axiom contexts must be replaced by extreme constants; a later extraction must therefore match occurrence slots, rather than merely rename live labels. The preparation below records both features. Its contraction residues are indexed by their future focus positions in a fixed finite tree.

For a selected antichain $I$, let $d(i)$ be the positive depth of source $i$, and let $n_i$ count its unprotected occurrences in the complete input $X_i$. The induction parameter is
\[
                 \left(\sum_{i\in I}d(i),\ \sum_{i\in I}n_i\right).
\]
After all active occurrences of strictly lower sources have been removed, a connected unit that still contains an active selected-source occurrence can use only one copy family: no remaining residual vertex connects two families, and each terminal vertex has degree at most one. The surviving active selected-source occurrences in that family come from the unselected background of the corresponding initial input. This gives a strict bound for the count in the unit being processed, even though the total number of occurrences in the whole proof may have increased.

Sections~\ref{sec:calculus} and~\ref{sec:preparation} specify the calculus and its occurrence preparation. Section~\ref{sec:local-density} proves the local density transformation using the cycle rank of a label graph. Section~\ref{sep:section} gives the new separation argument; Section~\ref{sec:global} completes source elimination and recovers~\eqref{eq:D0}. Section~\ref{sec:semantics} derives strong standard completeness in the full bounded IUL signature. The density assertion is theorem-admissibility: it concerns proofs without additional hypothesis leaves. Relative derivations are used with explicitly stated complete-input conventions, and their assumptions are transformed when local density is applied.

\section{The hypersequent calculus}\label{sec:calculus}

Formulas are built from a countable set of variables using $\odot,\to,\wedge,\vee$ and $\bot,\top,t,f$. Write $\neg A=A\to f$. A sequent $\Gamma\Rightarrow\Delta$ consists of two finite multisets of formulas; a hypersequent is a finite multiset of sequents. Commas and bars denote the corresponding multiset unions. The empty sequent is one component, distinct from the empty hypersequent. Equal formulas and equal sequents can have different occurrences.

The initial sequents of $\GIUL$ are
\[
A\Rightarrow A,\qquad \Gamma\Rightarrow\top,\Delta,\qquad
\Gamma,\bot\Rightarrow\Delta,\qquad \Rightarrow t,\qquad f\Rightarrow.
\]
Its external structural rules and communication rule are
\[
\frac{G}{G\mid S}(EW),\qquad
\frac{G\mid S\mid S}{G\mid S}(EC),
\]
\[
\frac{G_1\mid\Gamma_1,\Pi_1\Rightarrow\Sigma_1,\Delta_1\qquad
G_2\mid\Gamma_2,\Pi_2\Rightarrow\Sigma_2,\Delta_2}
{G_1\mid G_2\mid\Gamma_1,\Gamma_2\Rightarrow\Delta_1,\Delta_2
\mid\Pi_1,\Pi_2\Rightarrow\Sigma_1,\Sigma_2}(COM).
\]
The unit and multiplicative rules are
\[
\frac{G\mid\Gamma\Rightarrow\Delta}{G\mid\Gamma,t\Rightarrow\Delta}(t_l),
\qquad
\frac{G\mid\Gamma\Rightarrow\Delta}{G\mid\Gamma\Rightarrow f,\Delta}(f_r),
\]
\[
\frac{G_1\mid\Gamma_1\Rightarrow A,\Delta_1\qquad
G_2\mid\Gamma_2,B\Rightarrow\Delta_2}
{G_1\mid G_2\mid\Gamma_1,\Gamma_2,A\to B\Rightarrow\Delta_1,\Delta_2}(\to_l),
\]
\[
\frac{G\mid\Gamma,A\Rightarrow B,\Delta}{G\mid\Gamma\Rightarrow A\to B,\Delta}(\to_r),
\qquad
\frac{G\mid\Gamma,A,B\Rightarrow\Delta}{G\mid\Gamma,A\odot B\Rightarrow\Delta}(\odot_l),
\]
\[
\frac{G_1\mid\Gamma_1\Rightarrow A,\Delta_1\qquad
G_2\mid\Gamma_2\Rightarrow B,\Delta_2}
{G_1\mid G_2\mid\Gamma_1,\Gamma_2\Rightarrow A\odot B,\Delta_1,\Delta_2}(\odot_r).
\]
For $k\in\{1,2\}$ the lattice rules are
\[
\frac{G\mid\Gamma,A_k\Rightarrow\Delta}{G\mid\Gamma,A_1\wedge A_2\Rightarrow\Delta}(\wedge_{lk}),
\qquad
\frac{G\mid\Gamma\Rightarrow A_k,\Delta}{G\mid\Gamma\Rightarrow A_1\vee A_2,\Delta}(\vee_{rk}),
\]
\[
\frac{G_1\mid\Gamma\Rightarrow A,\Delta\qquad G_2\mid\Gamma\Rightarrow B,\Delta}
{G_1\mid G_2\mid\Gamma\Rightarrow A\wedge B,\Delta}(\wedge_r),
\]
\[
\frac{G_1\mid\Gamma,A\Rightarrow\Delta\qquad G_2\mid\Gamma,B\Rightarrow\Delta}
{G_1\mid G_2\mid\Gamma,A\vee B\Rightarrow\Delta}(\vee_l).
\]
Finally, cut has the form
\[
\frac{G_1\mid\Gamma_1,A\Rightarrow\Delta_1\qquad
G_2\mid\Gamma_2\Rightarrow A,\Delta_2}
{G_1\mid G_2\mid\Gamma_1,\Gamma_2\Rightarrow\Delta_1,\Delta_2}(CUT).
\]
We use the cut-elimination and algebraic-completeness results for this calculus from~\cite{MM2007}. Split external contexts are equivalent to the usual shared-context presentation: external weakening supplies a common context, and external contraction removes its duplicates. In particular, a theorem has a finite cut-free proof. The displayed multiple-conclusion presentation also agrees with the rule convention in~\cite[Definition~4 and Lemma~1]{Wang2019}. The auxiliary target derivations below may contain cuts; no relative cut-elimination assertion for arbitrary hypersequent hypotheses is required.

\section{Preparing a proof and recording its sources}\label{sec:preparation}

Fix a finite cut-free proof $\pi$ of~\eqref{eq:G0}. Each rule has specified principal component occurrences; all other components are background. Proof positions are ordered with the root least. We place the two foci of a binary inference on its two distinct premise edges.

\subsection{Pruning weakening and separating lattice contexts}

\begin{lemma}[Weakening pruning]\label{pre:pruning}
From a cut-free proof of a nonempty $H$ one can obtain a cut-free proof without external weakening of a nonempty component submultiset $H^-\subseteq H$.
\end{lemma}
\begin{proof}
Induct from leaves to root, retaining actual complete component occurrences. At an external weakening keep the retained premise. At a contraction keep its retained background if no contracted occurrence survives; keep the single surviving contracted occurrence if there is one; otherwise contract precisely the surviving designated occurrences. The returned hypersequent is nonempty by induction.

Replay a unary rule when its focus survives, and otherwise return its retained background. Replay a binary rule when both foci survive. If a focus is absent, return that premise's nonempty retained background and leave the other proof unused. These alternatives also cover COM and the ordinary lattice rules. In a replayed lattice rule the retained focus sequents are unchanged, so their required internal contexts still agree. Every returned conclusion is an occurrence submultiset of the original one.
\end{proof}

Apply the lemma to obtain a proof $\pi^-$ of $G_0^-\subseteq G_0$. Next use the generalized lattice rules
\begin{equation}\label{pre:meet}
\frac{B_1\mid\Gamma_1\Rightarrow A,\Delta_1\qquad
B_2\mid\Gamma_2\Rightarrow B,\Delta_2}
{B_1\mid B_2\mid\Gamma_1\Rightarrow A\wedge B,\Delta_1
\mid\Gamma_2\Rightarrow A\wedge B,\Delta_2}(\wedge_{rw}),
\end{equation}
\begin{equation}\label{pre:join}
\frac{B_1\mid\Gamma_1,A\Rightarrow\Delta_1\qquad
B_2\mid\Gamma_2,B\Rightarrow\Delta_2}
{B_1\mid B_2\mid\Gamma_1,A\vee B\Rightarrow\Delta_1
\mid\Gamma_2,A\vee B\Rightarrow\Delta_2}(\vee_{lw}).
\end{equation}

The next lemma recalls Wang's derivation of the generalized lattice rules~\cite[Lemma~2 and Definition~12]{Wang2019}.

\begin{lemma}\label{pre:lattice}
The generalized rules are derivable with cut in $\GIUL$. An ordinary lattice instance is replaced by its generalized instance followed by external contraction.
\end{lemma}
\begin{proof}
COM applied to identities gives $A\Rightarrow B\mid B\Rightarrow A$. Two ordinary meet-right steps, each using one additional identity, give
$A\Rightarrow A\wedge B\mid B\Rightarrow A\wedge B$.
Cut the two components successively with the supplied premises on $A$ and $B$ to obtain~\eqref{pre:meet}. Dually, ordinary join-left gives
$A\vee B\Rightarrow A\mid A\vee B\Rightarrow B$;
two cuts give~\eqref{pre:join}. When internal contexts agree, the two outputs are identical, and one external contraction gives the ordinary conclusion.
\end{proof}

Replace the ordinary two-premise lattice rules in $\pi^-$ accordingly. In the resulting source proof $\widehat\pi$, treat the generalized rules as primitive macros: their target cut derivations are not inserted. Thus the source proof remains free of cut and external weakening. Each generalized rule transmits the two internal contexts separately.

\subsection{Threads, frozen residues, and slots}

Join each background component occurrence to its unchanged successor, and at each contraction join both designated operands to the survivor. A thread ends at a premise focus of a noncontraction rule or at a root component; output components of noncontraction rules start new threads. Occurrences with the same terminal occurrence form a thread class. Along a thread the sequent shape is constant. At contractions fix matchings of equal formula occurrences, including repeated occurrences of $p$.

A thread containing a contraction and ending at a genuine focus defines a \emph{source}. Each premise of a noncontraction rule has at most one designated focus, so the marked premise edge uniquely locates the source in the proof tree. Its skeleton is the thread's common sequent with every bare $p$ occurrence marked as a \emph{slot}. Denote the finite source set by $\mathcal N$. A thread ending at a root component instead has that terminal reference. Distinct source positions, even with equal skeletons, remain distinct.

\begin{lemma}[Contraction expansion]\label{pre:expansion}
There is a finite source proof without cut, external weakening, or external contraction, whose root is $\widetilde G\mid\widetilde G^*$. Each component of $\widetilde G$ has the skeleton of a component of $G_0^-$. Each component of $\widetilde G^*$ has a specified source skeleton. The former skeletons have at most one slot.
\end{lemma}
\begin{proof}
Omit every contraction, retain its designated survivor as the original output, and carry its other operand as an additional frozen background to the root. Replay all other rules on their original foci; their external contexts admit the accumulated backgrounds. At binary steps take the union of both added backgrounds. A frozen occurrence is never subsequently focused.

Classify each frozen occurrence by its original thread. Root-terminal threads contribute to $\widetilde G$, together with the original surviving root; other threads contribute to $\widetilde G^*$. Fixed occurrence matchings preserve their skeletons. The root-terminal skeletons come from $G_0^-\subseteq G_0$, so have at most one slot. The surviving $G_0^-$ also ensures that $\widetilde G$ is nonempty.
\end{proof}

For position comparisons, let $\mathcal T$ be the position tree of $\widehat\pi$ with its premise edges marked at the foci. In passing to the expanded proof, keep the site of each omitted external contraction as a marked unary position in $\mathcal T$. It can be represented by an identity step on the expanded hypersequent: the marker records where the extra operand became frozen, and performs no contraction. All position comparisons and depths below refer to this same tree. Thus if a residual freezes at the marked position $b$ and has source $s$, then $s\le b$. Its source is a future focus, not its birthplace. If an auxiliary subtree contains that residual at its root but not its source position, the source lies on the path from the auxiliary root to the global root. This observation will be used when tracing labels through extractions.

No formula of the cut-free original proof contains $p$ properly: every formula has a forward descendant containing it as a subformula, whereas all root occurrences of $p$ are bare. The generalized lattice replacement and contraction expansion introduce no new compound formula shape. Consequently, every existing slot is a context occurrence, never a logical principal formula. It has exactly one successor on the same side of each retained rule. Its origin is either an identity $p\Rightarrow p$ or a context occurrence of a bound axiom.

Fill every nonidentity left slot and its successors with $\top$, and every nonidentity right slot and its successors with $\bot$. Bound axioms remain valid. Give each remaining $p\Rightarrow p$ a globally fresh label $a$, write it as $p_a\Rightarrow p_a$, and propagate both ends. Let $\tau$ be the resulting prepared proof, with root
\begin{equation}\label{pre:root}G\mid G^*.\end{equation}
At each node every live label occurs once on each side. Distinct binary premises have disjoint label sets, because they have disjoint sets of identity leaves.

A permitted decoration fills a left slot with $p_a$ or $\top$, and a right slot with $p_a$ or $\bot$. Unmarked constants are not slots. The \emph{decorated root range} consists of all permitted decorations of the certified terminal and source skeletons, with arbitrary finite multiplicities and their certificates retained.

\begin{proposition}[Preparation certificate]\label{pre:certificate}
The finite proof $\tau$, its source tree, and its skeletons satisfy:
\begin{enumerate}[label=(\roman*)]
\item Every node is nonempty and closed; binary premises have disjoint live labels. The proof uses generalized lattice rules and contains neither cut nor external weakening or contraction.
\item Each residual has one source certificate and stays frozen from its omitted contraction to the root. Its skeleton matches the actual focus at that source position.
\item Each terminal has at most one slot. Its allowed unnumbered decorations are among the components of $G'$ and the forms
\[
\Gamma_a,p\Rightarrow\Delta_a,\quad
\Pi_b\Rightarrow p,\Sigma_b,\quad
\Gamma_a,\top\Rightarrow\Delta_a,\quad
\Pi_b\Rightarrow\bot,\Sigma_b.
\]
\item A boundary slot in an extracted rule fragment can be filled by its actual current decoration and propagated through the retained suffix. Complete auxiliary proofs keep their internal decorations and receive fresh labels.
\end{enumerate}
\end{proposition}
\begin{proof}
The preceding constructions prove (i)--(iii). For (iv), boundary slots never become logical principal formulas, change sides, split, or disappear. The generalized lattice rules impose no equality between the separately transmitted contexts. Thus propagating a boundary decoration preserves every rule instance, including a change between a live label and a permitted constant. Internal identities keep paired labels, and internal bound axioms remain unchanged. Closed complete inputs supply the mates of their boundary labels, possibly in external backgrounds. Uniformly fresh auxiliary proofs then preserve closure and premise disjointness.
\end{proof}

\begin{remark}
Skeleton matching licenses an instance of an open rule fragment. It does not license contraction of two differently decorated blocks. A source remains a source even when all its slots are constant-filled, and its occurrence must still be counted during separation.
\end{remark}

\section{The local density transformation}
\label{sec:local-density}

\subsection{The numbered calculus}

\begin{definition}[Safe numbered calculus]
\label{den:calculus}
The calculus $\Om$ for $\GIUL$ has a distinguished variable $p$, which occurs only as a whole sequent formula and never inside a compound formula.
Its occurrences are written $p_a$, with $a$ a label. At any node, each label occurs at most once on the left and at most once on the right, across the entire hypersequent.
Write $L(H)$ and $R(H)$ for the sets of labels occurring on the respective sides of $H$.
A hypersequent is \emph{closed} when $L(H)=R(H)$.
Two hypersequents are \emph{disjoint} when their complete label sets are disjoint.

Every node of an $\Om$ derivation is closed. The premises of each two-premise rule are disjoint.
The initial sequent involving $p$ is $p_a\Rightarrow p_a$; the contexts of the $\top_r$ and $\bot_l$ initial sequents contain no $p$.
The ordinary one-premise logical rules, $\to_l$, $\odot_r$, and COM are retained, with $p$ never a logical principal formula.
The ordinary $\wedge_r,\vee_l$ rules are replaced by the generalized rules \eqref{pre:meet} and \eqref{pre:join}.
There is no external weakening and no cut in $\Om$.
Ordinary external contraction is replaced by the strictly constrained rule defined below.
An identity step $H/H$ may be inserted or omitted.
\end{definition}

Slots, source identifiers and passive marks are occurrence metadata. Their constant fillings, including $\top$ in a left slot and $\bot$ in a right slot, are ordinary $p$-free formulas for the purposes of this section.
The local density transformation therefore applies to every actually instantiated derivation produced by the slot construction.

\begin{definition}[Strict closed copies and contraction]
\label{den:strict-copy}
Disjoint closed hypersequents $C,C'$ are \emph{strict copies} if there is one bijection
\[
 \rho:L(C)=R(C)\longrightarrow L(C')=R(C')
\]
whose simultaneous action on all left and right occurrences transforms $C$ into $C'$.
Non-$p$ formulas and their multiplicities are unchanged; a permutation of components is allowed.
The strict contraction rule is
\[
 \frac{B\mid C\mid C'}{B\mid C}\ (\ECs),
\]
where $C,C'$ are nonempty strict closed copies and the whole premise satisfies the preceding label conditions.
In the separation construction, require the correspondence to preserve terminal or source certificates, marked slot positions and their fillings (with live labels renamed by $\rho$), and the stacks of protection marks. These are data of the decorated occurrences. The history of which copy supplied an occurrence is recorded separately in the proof and is not compared by this rule: contraction deletes $C'$ and leaves the history of each occurrence of $C$ unchanged.
\end{definition}

The same bijection must act on both ends of each label. Separate left and right bijections do not define the contraction rule.
Notice also that $B$ is closed in an application of $\ECs$: the entire premise is closed, the two contracted blocks are closed, and same-side uniqueness excludes any shared label.

A closed input may be used at finitely many leaves through whole-input uniform fresh renamings. This is an assumption convention, not a rule that changes the wiring of an input. Its density images will all be identical.

\subsection{Closed units and their density images}

\begin{definition}[Label graph]
\label{den:graph}
For a closed hypersequent $H$, let $\mathcal G(H)$ be the finite multigraph whose vertices are component occurrences and whose edge labelled $a$ joins the component containing the left $p_a$ to the component containing the right $p_a$.
Loops and parallel edges are permitted. The two ends retain their left/right roles, although undirected connectivity determines the closed units.
\end{definition}

\begin{lemma}[Graph description of closed units]
\label{den:units}
A component submultiset of a closed $H$ is closed exactly when it is a union of connected components of $\mathcal G(H)$.
Consequently, the minimal nonempty closed subhypersequents are precisely the graph components.
For such a unit $K$, put
\[
 e(K)=|L(K)|,\qquad v(K)=|K|,\qquad b(K)=e(K)-v(K)+1.
\]
Then $b(K)\ge0$.
\end{lemma}
\begin{proof}
Each label has exactly one left end and one right end in $H$.
A chosen vertex set is closed if and only if every edge having one end in it also has its other end in it.
This is exactly the condition of being a union of connected components.
A finite connected multigraph has a spanning tree with $v(K)-1$ edges, so $e(K)\ge v(K)-1$.
The argument includes a single isolated vertex and vertices with loops.
\end{proof}

Let $\Gamma_K$ and $\Delta_K$ be the multiset unions of all non-$p$ formulas on the respective sides of $K$.
Define
\begin{equation}
 D(K)=\Gamma_K\Rightarrow\Delta_K,t^{b(K)},\qquad
 D(H)=\mathop{\mid}_{K\in\operatorname{Comp}(\mathcal G(H))}D(K).
 \label{den:d-definition}
\end{equation}
Here $t^r$ means $r$ separate succedent occurrences of $t$, not a fusion power.
A $p$-free component is an isolated vertex with $e=0,v=1,b=0$ and is unchanged by $D$.
The empty sequent $\Rightarrow$ is still one vertex and must not be confused with an empty hypersequent.
A one-vertex unit with $r$ loops contributes $r$ inserted copies of $t$; in particular,
\[
 D(p_a\Rightarrow p_a)=\Rightarrow t.
\]

\begin{lemma}[Two elementary invariances]
\label{den:graph-identities}
The following statements hold.
\begin{enumerate}
\item If $C'$ is a strict closed copy of $C$, then $D(C')=D(C)$ as unnumbered hypersequent multisets.
\item If $K$ is obtained from disjoint connected units $K_1,K_2$ by identifying one chosen vertex from each, without deleting any edge, then
\[
 e(K)=e(K_1)+e(K_2),\quad v(K)=v(K_1)+v(K_2)-1,
 \quad b(K)=b(K_1)+b(K_2).
\]
\end{enumerate}
\end{lemma}
\begin{proof}
For the first assertion, the uniform bijection gives a graph isomorphism preserving component formulas, edge ends, connectivity, and the numbers of vertices and edges.
For the second, the resulting graph is connected, its edge count is unchanged, and exactly two vertices have been identified. Substitution in the definition of $b$ gives the formula.
\end{proof}

\subsection{Preservation of derivability}

\begin{theorem}[Local density transformation]
\label{den:local}
If $\Om$ has a finite derivation of a closed $H$ from closed inputs $F_1,\ldots,F_s$, with whole-input uniform fresh copies allowed at its leaves, then
\[
 D(F_1),\ldots,D(F_s)\ \vdash_{\GIUL}\ D(H).
\]
In particular, $\Om\vdash H$ implies $\GIUL\vdash D(H)$.
The target derivation may contain cuts.
\end{theorem}
\begin{proof}
Induct on the source derivation.
At every step, retain as external context the density images of the complete graph units not containing the active components.
One must use complete units here: an arbitrary original external context need not itself be closed.

\paragraph{Leaves.}
An input leaf has the indicated density image; uniform fresh copies give the same image by Lemma~\ref{den:graph-identities}.
The axiom $p_a\Rightarrow p_a$ becomes $\Rightarrow t$.
Every other initial sequent is $p$-free, including the contexts of $\top_r$ and $\bot_l$, and hence is unchanged.
Thus the identity, bound and multiplicative-constant initial sequents are all accounted for.

\paragraph{One-premise rules.}
In $\to_r,\odot_l,\wedge_{l1},\wedge_{l2},\vee_{r1},\vee_{r2},t_l,f_r$, the principal formulas are $p$-free.
The graph of the active unit and its number $b$ are unchanged.
Its non-$p$ formulas undergo the same rule, with all other formulas of that unit and its inserted $t$ occurrences in the appropriate contexts.
Apply that rule to the corresponding density component.
An identity step is immaterial.

\paragraph{The rules $\odot_r$ and $\to_l$.}
The active components belong to units $K_1,K_2$ in disjoint premises.
Either rule identifies their active vertices, while performing its specified transformation of the non-$p$ principal formulas.
Lemma~\ref{den:graph-identities} gives the sum $b(K_1)+b(K_2)$ for the new unit.
Apply the same logical rule to $D(K_1),D(K_2)$; its contexts contain exactly the other non-$p$ formulas and the inserted $t$ occurrences needed in the conclusion.

\paragraph{The rules $\wedge_{rw}$ and $\vee_{lw}$.}
These rules do not identify the active vertices. Each input unit retains its own ports, edges, and cycle number.
Only its non-$p$ principal formula changes.
Apply the corresponding derived rule from Lemma~\ref{pre:lattice} to the two density components.
The possibly different contexts, including their different numbers of inserted $t$ occurrences, cause no difficulty.

\paragraph{COM: the graph alternatives.}
Let $K_1,K_2$ be the input units containing the two active components, and write $b_w=b(K_w)$.
COM splits each active vertex into two half-vertices, distributes its original ports and non-$p$ formulas between them, and identifies the corresponding half-vertices across the premises.
Let the resulting active vertices be $S_3,S_4$.
The affected part contains $e(K_1)+e(K_2)$ edges and $v(K_1)+v(K_2)$ vertices.
Every other affected vertex is connected, along an old path, to one of the split half-vertices.
There are therefore at most two output units, distinguished by whether $S_3,S_4$ are connected.
This argument includes loops, parallel edges and a $p$-free input unit.

Suppose first that $S_3,S_4$ lie in a single unit $K$.
Then
\[
 b(K)=b_1+b_2-1.
\]
Since $b(K)\ge0$, at least one of $b_1,b_2$ is positive.
Choose, say, one definition-inserted $t$ in the first input image and write
\[
 D(K_1)=\Lambda_1\Rightarrow\Theta_1,t,
 \qquad D(K_2)=\Lambda_2\Rightarrow\Theta_2.
\]
Use $t_l$ on the second component and then cut on that chosen $t$:
\[
 \frac{\Lambda_1\Rightarrow\Theta_1,t\qquad
       \dfrac{\Lambda_2\Rightarrow\Theta_2}
       {\Lambda_2,t\Rightarrow\Theta_2}(t_l)}
 {\Lambda_1,\Lambda_2\Rightarrow\Theta_1,\Theta_2}(\mathrm{CUT}).
\]
The conclusion combines all non-$p$ formulas and has one fewer inserted $t$, exactly as required for $D(K)$.
Original formula occurrences equal to $t$, if present, are left untouched; the occurrence selected for this cut is one inserted by \eqref{den:d-definition}.

Suppose instead that $S_3,S_4$ are in different output units.
In the graph obtained by splitting just the active vertex of $K_w$, its two half-vertices must already be disconnected: a path between them would persist after the cross-premise identifications and connect $S_3$ to $S_4$.
The split graph has exactly two units $K_{3w},K_{4w}$, one containing each half-vertex.
Splitting retains both ends of every label, so these graph units are closed.
We use them only for counting; no proof of the split hypersequent is assumed.
Identifying their half-vertices recovers $K_w$, whence
\[
 b_w=b(K_{3w})+b(K_{4w}).
\]
Let $\Lambda_{jw}$ and $\Theta_{jw}$ collect their non-$p$ left and right formulas, and include $t^{b(K_{jw})}$ in $\Theta_{jw}$.
The two input density components are
\[
 \Lambda_{3w},\Lambda_{4w}\Rightarrow\Theta_{3w},\Theta_{4w}
 \qquad(w=1,2).
\]
A single application of COM gives
\[
 \Lambda_{31},\Lambda_{32}\Rightarrow\Theta_{31},\Theta_{32}
 \ \mid\ 
 \Lambda_{41},\Lambda_{42}\Rightarrow\Theta_{41},\Theta_{42}.
\]
Each final unit identifies the corresponding half-vertices from two disjoint split units.
Its cycle number is their sum by Lemma~\ref{den:graph-identities}.
The displayed components are consequently exactly the two output density components.

\paragraph{Strict closed contraction.}
For $B\mid C\mid C'\to B\mid C$, closedness and label uniqueness exclude edges between the three blocks.
Thus
\[
 D(B\mid C\mid C')=D(B)\mid D(C)\mid D(C').
\]
Lemma~\ref{den:graph-identities} gives $D(C')=D(C)$.
Use ordinary external contraction separately on the corresponding density components of the two blocks.
This works with arbitrary component multiplicities, including $p$-free units, and yields $D(B)\mid D(C)$.
These cases exhaust the rules of $\Om$.
\end{proof}

\begin{example}\label{den:example}
Communication applied to $p_a\Rightarrow p_a$ and $A\Rightarrow A$ gives
$A\Rightarrow p_a\mid p_a\Rightarrow A$.
The first premise graph has one vertex and a loop, so its density image is $\Rightarrow t$; the second image is $A\Rightarrow A$.
The output graph has two vertices and one edge, so its image is again $A\Rightarrow A$.
This is the connected case above: the loop contribution is removed by a cut on the inserted $t$, using $A,t\Rightarrow A$.
\end{example}

\begin{remark}
Theorem~\ref{den:local} transforms the assumptions as well as the conclusion.
It does not assert $F\vdash D(F)$ for an arbitrary closed hypothesis.
It also explains the restriction on contraction: one common label bijection preserves the graph units and their cycle ranks, whereas independent left and right renamings need not do so.
\end{remark}

\section{Separation by depth and multiplicity}
\label{sep:section}

Fix the prepared tree $\mathcal T$ and its finite source set $\mathcal N$
from Proposition~\ref{pre:certificate}. The order on positions is
root-minimal: $s\le t$ means that the path from $t$ to the root passes
through $s$. In particular, the positions below a given position form a
chain. A residual has the skeleton of its designated source focus, whereas
a terminal component has the skeleton of an original end component. These
certificates, including their marked slots, remain attached to occurrences.
We call an allowed decoration of one of these skeletons a component in the
\emph{decorated range}.

The following proof first removes all active residual occurrences whose sources lie strictly below the selected antichain. It then treats the remaining active bad occurrences one closed unit at a time. The two operations decrease, respectively, the
total depth of the selected positions and the multiplicity of their
selected source types. Counts of the other source types are unnecessary.

\subsection{Complete inputs and extraction}

We recall that the label graph of a closed hypersequent has component
occurrences as vertices and live labels as edges. Its connected components,
including label-free isolated vertices, are its closed units. Every
terminal vertex has degree at most one, since its skeleton has at most one
marked slot. In a strict closed contraction, the renaming acts on both ends of every live label as in Definition~\ref{den:strict-copy}. The deleted block contributes no vertex, edge or occurrence history to the survivor. In particular, two copies of an untouched closed background can contract even when they were introduced at different leaves of the derivation.

\begin{definition}[Input copies and protection]
\label{sep:conventions}
A derivation from closed inputs $X_1,\ldots,X_m$ may use finitely many
hypothesis leaves, each a uniform fresh renaming of one complete $X_i$.
Only live labels are renamed; the actual constant fillings and occurrence
certificates are copied. All binary combinations use disjoint label sets.

A residual occurrence is \emph{passive} when it carries a nonempty stack
of protection marks, and \emph{active} otherwise. Passive occurrences are
never selected as elimination foci. They may only be carried as background,
copied with a complete input or proof, or deleted by strict closed
contraction. Marks present at entry to a construction are permanent for
that construction. It may add temporary marks, but must remove exactly its
own marks before returning.
\end{definition}

For an application of an extraction template, distinguish the residuals carried unchanged as extra background of its complete inputs from those supplied by the retained part of the prepared tree (including imported auxiliary premises). We call only the latter \emph{newly supplied}. Copying a derivation copies these distinctions at its internal steps; its end components, when inserted at a leaf of a further derivation, are input components at that boundary.

The convention on hypothesis leaves is not a rule deriving every fresh
copy from one fixed-labelled hypothesis. If an input has a proof without
hypotheses, each allowed leaf does have such a proof: uniformly rename
the complete input proof, extending the prescribed boundary renaming to
all its internal labels. Substitution at the finitely many used leaves is
then legitimate. Protection marks are occurrence annotations and add no
inference rule.

For a hypersequent $H$ in the decorated range, let $\supp_c(H)$ be the
set of source positions of its residual occurrences, whether active or
passive. Terminal certificates do not contribute to this set.
For a nonempty source antichain $I$, write
\[
 \downarrow I=\{s\in\mathcal N:(\exists i\in I)\ s\le i\},
 \qquad
 \Par(I)=\{s\in\mathcal N:(\forall i\in I)\ s\parallel i\}.
\]
An active residual is \emph{bad relative to $I$} if its source does not
belong to $\Par(I)$; a residual with source in $\Par(I)$ is called good.
Good occurrences may be temporarily protected. This changes neither
their source nor the final classification to be proved.

To form an extraction template, open the designated focus occurrences in
the fixed undecorated preparation tree. Each open leaf replaces its
original premise subtree and retains only the designated focus skeleton.
At instantiation this leaf receives a complete input $B\mid S'$ with
designated occurrence $S'$. Its background $B$ is carried along the
retained continuation.

Proceed towards the root. At a unary rule, replay the rule if the
retained fragment contains its focus. Otherwise skip the rule and pass
the fragment on unchanged. At a binary rule with selections in only one
premise subtree, replay the rule with the complete other premise if the
fragment contains its focus. If the focus is absent, pass the fragment
on unchanged and omit the other premise. When both premise subtrees
contain selections, combine their fragments if both foci survive.
Otherwise keep a fragment lacking its focus and skip the rule. All its
retained components are background at that step. If both fragments
lack their foci, either may be kept. The originally declared cuts
remain recorded even when their fragments are discarded.

\begin{lemma}[Slot instantiation]
\label{sep:slots}
At each used open leaf of an extraction template, let $B_a\mid S_a'$ be
a complete closed input whose designated occurrence has the required
source skeleton. Instantiating its boundary slots with the actual
decorations of $S_a'$, carrying $B_a$ as background, and freshening the
complete inputs and complete auxiliary proofs yields a legitimate closed
$\Om$ derivation.
\end{lemma}
\begin{proof}
A boundary slot is an occurrence, not an equation between two labels in
the original tree. Its value is supplied by the current input. It has a
unique successor on the same side at every retained rule and is never a
logical principal formula. Thus propagating its current value gives
another instance of each rule. This includes replacing a constant-filled
boundary slot by a live slot. Ordinary unmarked constants are unchanged.
The generalized lattice rules transmit the two premise contexts
separately, so no equality between their independently instantiated
decorations is required.

Each complete auxiliary proof keeps its internal decorations; its
identity labels are refreshed simultaneously at both ends. An internal
slot introduced by a bound axiom is kept at its prescribed
constant filling. A live input label has both endpoints in the whole
input, possibly with one or both in $B_a$. Each endpoint is transmitted
once. Internal live labels occur in paired fresh identities. Consequently
closure and same-side uniqueness hold at every node, and the premises of
each binary rule are label-disjoint. All carried background occurrences
keep their actual decorations and certificates.
\end{proof}

\begin{lemma}[Joint extraction and source exclusion]
\label{sep:joint}
Let $I$ be a nonempty source antichain. For each $i\in I$, let $X_i$ be a complete closed input in the decorated range and choose one active residual occurrence of source $i$ in $X_i$. There is a finite
extraction using a nonempty subset of these inputs, each once. In every
used input the selected occurrence is consumed once and its remaining
background is carried once. Every newly supplied residual has source $s$
satisfying
\begin{equation}
                  i\not\le s\qquad(i\in I).
                  \label{sep:exclusion}
\end{equation}
The exclusion includes unused selections. The output is nonempty,
closed, and in the decorated range.
\end{lemma}
\begin{proof}
Fix the choices made in the extraction. At an opened focus of source
$i$, record the one-term list $(i)$. Passing on one selected fragment
preserves its list, including when the other premise is imported as a
complete auxiliary proof. Combining two selected fragments concatenates
their lists. The two premise subtrees are disjoint and each selected
source has a unique focus position, so the lists have no common index.
It follows by induction on the retained tree that its open input leaves give a nonempty list of distinct source indices.
A retained selection is consumed at its
source focus. Its additional current background follows the unique
retained path; it does not determine the pruning of original fragments.
All retained inferences are legal by Lemma~\ref{sep:slots}.

If a newly supplied residual had source $s\ge i$, its freezing position
$b$ would satisfy $i\le s\le b$. Its original occurrence therefore lies
in the region cut away at $i$. It cannot be supplied by the retained
continuation below that cut. Nor can it enter through a later auxiliary
premise: while the selection is retained, that premise is a disjoint
subtree. If the selection is discarded at a binary node, its entire
premise subtree thereafter remains within the already traversed side;
it cannot reappear as a later auxiliary premise. This proves
\eqref{sep:exclusion} for every declared selection. The argument uses
source endpoints and freeze positions, not formula birth positions.

Every retained original component ends at its certified residual or
terminal occurrence, with the same slot skeleton. Every component carried from an input background already lies in the decorated range by hypothesis and retains its certificate and slot fillings up to the uniform renaming. Thus the entire output lies in the range, and it is closed by Lemma~\ref{sep:slots}. Every returned fragment contains an
actual component, so the output is nonempty.
\end{proof}

\begin{lemma}[Origin of incomparable residuals]
\label{sep:families}
Consider a finite composition of extraction templates and strict closed
contractions whose elimination foci lie in $\downarrow I$. Every newly
supplied residual of source in $\Par(I)$ has all its live labels in one
complete fresh auxiliary-proof family, rather than in a boundary-input
family. Such an occurrence is never subsequently selected as a focus.
\end{lemma}
\begin{proof}
Consider the step at which the residual is newly supplied and trace its component in the prepared tree back to its freezing position $b$. Write $s$ for its certified source, so that $s\le b$. In a retained template the original positions outside the imported auxiliary subtrees belong to continuations from retained open foci. If $b$ is on such a continuation from $u$, then $s\le b\le u$. Since $u\le i$ for some $i\in I$, this rules out $s\in\Par(I)$. If a fragment is discarded, none of its components is supplied by that fragment.

The remaining possibility is that the already frozen component enters as background of an imported auxiliary proof. It is never focused in the continuation; its labels therefore belong to that single fresh proof. This argument concerns the freezing position: it does not require a label's identity leaf and its certified source to be in the same subtree. Repeat the argument at the supplying step of each template in a composition. A residual with $s\in\Par(I)$ cannot itself be a subsequent focus in $\downarrow I$; background transport preserves its origin, copying gives a fresh copy of that origin, and strict contraction either retains or deletes the entire occurrence.
\end{proof}

\begin{lemma}[Closed-background extension]
\label{sep:context}
Suppose a finite derivation from closed inputs $U,V_1,\ldots,V_t$ to $F$
uses $U$ at least once. If $C$ is closed and its labels are disjoint from
the entire derivation, there is a derivation from
$C\mid U,V_1,\ldots,V_t$ to $C\mid F$ in which $C$ remains background.
\end{lemma}
\begin{proof}
Attach a fresh complete copy of $C$ at every used copy of the $U$ leaf,
and carry it as background while reproducing the derivation. Existing
contractions act on their old closed operands. At the root the added
blocks have the same certificates, slot fillings up to the whole-copy renaming, and protection marks. They are therefore strict copies of $C$. Contract them to one, keeping the history of the chosen copy; no two histories are identified. If $C$ is empty, no contraction is needed.
Whenever necessary, the stipulated freshness is obtained by renaming the
finite derivation and then matching its complete boundary inputs.
\end{proof}

If a derivation ignores $U$, the lemma cannot add $C$. Below we use that
alternative only when the independent conclusion from the other inputs
already satisfies the whole current separation requirement. Neither
alternative extracts $U$ as a consequence of $C\mid U$.

\subsection{The separation theorem}

For $s\in\mathcal N$, let $d(s)$ be one plus the depth of its position
in $\mathcal T$. Thus $d(s)\ge1$ and $s<t$ implies $d(s)<d(t)$.
For a hypersequent $Y$ in the decorated range with its current
protection marks, let $n_i(Y)$ count its active residual occurrences of
source $i$. This includes occurrences whose slots are all filled with
constants. For a call with inputs $(X_i)_{i\in I}$, put $n_i=n_i(X_i)$
at entry and define
\begin{equation}
 W(I)=\sum_{i\in I}d(i),\qquad
 V(I,(X_i))=\sum_{i\in I}n_i.
 \label{sep:measure}
\end{equation}

\begin{theorem}[Separation with passive background]
\label{sep:main}
Let $I\subseteq\mathcal N$ be a nonempty antichain. For each $i\in I$,
let $X_i$ be a nonempty closed hypersequent in the decorated range whose
active residuals have sources at most $i$, including at least one of
source $i$. Its passive residuals may have arbitrary sources.

There is a finite derivation from fresh complete copies of these inputs
to a nonempty closed hypersequent $F$ in the decorated range such that
every residual of $F$ is either a copied descendant of an initially
passive input occurrence or has source in $\Par(I)$. All temporary
marks introduced by the construction are removed on return.

The derivation uses extraction templates and strict closed contractions.
Its elimination foci lie in $\downarrow I$, each template has at most
$|I|$ used focus leaves, and every newly supplied residual of
each template satisfies \eqref{sep:exclusion} for the original $I$.
\end{theorem}

We isolate the counting step before proving the theorem. For an active
source $q\in\downarrow I\setminus I$, put
\begin{equation}
 C_q=\{i\in I:q\le i\},\qquad
 J_q=\{q\}\cup\{i\in I:q\parallel i\}.
 \label{sep:lower-frontier}
\end{equation}
Every $i\in I$ lies above some $j\in J_q$. Hence
$\Par(J_q)\subseteq\Par(I)$: a source comparable with $i$ either lies
above $i$, or lies on the same root-to-$i$ path as $j$, and is therefore
comparable with $j$.

\begin{lemma}[Copy histories and the unit count]\label{sep:copy-history}
Under the input hypotheses of Theorem~\ref{sep:main}, choose an active source-$i$ occurrence $r_i$ in each $X_i$ and apply Lemma~\ref{sep:joint}. Let $H_0$ be the resulting output, with its new good residuals protected. For each used $X_i$, let $A_i$ be the set of its active source-$i$ occurrences at entry and put $R_i=A_i\setminus\{r_i\}$. Since $r_i\in A_i$ and $|A_i|=n_i$, we have $|R_i|=n_i-1$.

Consider any finite sequence starting from $H_0$ of the following
replacements. At a current output $H$, choose an active lower source
$q\in\downarrow I\setminus I$. Use $H$ as the $q$ input, temporarily
marking every active occurrence except those of source $q$. The other
inputs are fresh copies of the original $X_j$ for $j\in J_q\setminus\{q\}$,
with their original marks. Use a derivation made of extraction templates
and strict contractions, with foci in $\downarrow J_q$, such that every
output residual is a background descendant of a passive occurrence of
these inputs or has source in $\Par(J_q)$. Require the derivation to preserve the marks present on its input descendants and to discharge all marks it introduces internally. On return, remove only the temporary marks placed on $H$ for this replacement, wherever their descendants survive. The lemma assumes these derivations are given;
it does not assert their existence.

If the final output has no active lower source, every closed unit $U$
containing an active bad occurrence admits an index $i$ of a used
initial input and an injection
\[
 \{\text{active bad occurrences of }U\}\hookrightarrow R_i .
\]
All these occurrences have source $i$. In particular,
\begin{equation}
                   1\le n_i(U)\le n_i-1 .
                   \label{sep:unit-drop}
\end{equation}
\end{lemma}
\begin{proof}
Give each used input copy and each complete auxiliary proof of the first
extraction a distinct family name, and give each live label the name of
the copy from which it came. Both ends of a label have the same name.
An occurrence carried from $r\in R_i$ also receives the record
$(h,r)$, where $h$ names that copy of $X_i$. This records even an
occurrence with no live label. In a fresh copy of a whole proof or input,
extend every inherited family name by the same fresh copy address,
retaining distinctions between families already present. Independently
introduced inputs and auxiliary proofs receive fresh names. These
names record the ancestry of the actual proof tree. They are not
decorations that must agree in a strict contraction: one operand is
deleted, and the other's records are unchanged.

At $H_0$, every active residual of source in $I$ carries a record
$(h,r)$ as above: the designated occurrence was consumed, no other
selected input can supply this source, and Lemma~\ref{sep:joint} excludes
a new residual of that source. Any live labels on this occurrence have
family $h$. Each initially passive occurrence comes from just one input,
and every newly supplied good residual comes from one auxiliary family
by Lemma~\ref{sep:families}. Consequently a residual incident with edges
of two different families can only be an active lower-source occurrence.
Also, all active bad sources lie in $\downarrow I$: an inherited one
lies there by the input hypotheses, and a newly supplied bad source is
comparable with a member of $I$ but cannot be above it by
\eqref{sep:exclusion}.

These assertions persist at the end of each replacement, after its
temporary marks have been removed. Expand its templates, stopping at
the boundary of its distinguished and control inputs. Trace each
surviving residual to that boundary or to the template that supplied it.
\begin{enumerate}[label=(\roman*),nosep]
\item A passive occurrence of the whole-$H$ input is only carried,
copied or deleted. Removing this replacement's mark restores its
previous state. In particular every previously active occurrence of a
source in $I$ was protected, and a previously mixed lower-source
occurrence, if returned, is active again.
\item A passive occurrence from a fresh control $X_j$ retains its
original mark; its labels all have that control copy's family. Its
active occurrences at entry have sources at most $j$ and thus none can be carried
as an active background occurrence into $\Par(J_q)$. The only active
source of the distinguished input was $q$, which is excluded for the
same reason.
\item An output occurrence not carried from an input is supplied by a
template in the expanded derivation (possibly copied subsequently).
It must have source in $\Par(J_q)$ by the output hypothesis.
Lemma~\ref{sep:families}, applied with $J_q$ to the composition, puts
all its live labels in a single auxiliary family. Its source lies in
$\Par(I)$ and hence is not a selected source.
\end{enumerate}
In (i), an occurrence with record $(h,r)$ has at most one successor
with that same record: each background step carries it once, substitution
at different leaves uses different copy addresses, and strict contraction
does not identify two occurrences. This proves by induction on successive
replacements that at any one output there are never two surviving
records with the same pair $(h,r)$. Cases (ii) and (iii) create no
active occurrences with source in $I$. The conclusions still hold if
the replacement does not use its $H$ input.

Once all active lower-source occurrences have been eliminated, no residual vertex can change the
family along a graph path; a terminal vertex has degree at most one
and cannot change it either. In a unit containing an edge all edges
therefore have one family history $h$. If there is an active bad
occurrence in this unit, it has a selected source $i$ and is incident
with an edge; its record identifies $h$ as a copy of the used $X_i$.
Every other active bad occurrence in the unit has the same family.
For this unit, $h$ is fixed, so the map $(h,r)\mapsto r$ is injective into $R_i$. Other units may carry different copy histories.
If the chosen occurrence has no live label, its unit is an isolated
vertex; use its own record to obtain the same injection. This proves
\eqref{sep:unit-drop}.
\end{proof}

\begin{proof}[Proof of Theorem~\ref{sep:main}]
We use well-founded induction on the pair
\[
                       (W(I),V(I,(X_i)))\in\mathbb N^2
\]
in lexicographic order. The assertion is quantified over all passive
backgrounds, allowed decorations, and finite input multiplicities.

\paragraph{Initial extraction.}
Apply Lemma~\ref{sep:joint}, selecting one active source-$i$ occurrence
from each $X_i$, and denote the result by $H_0$. Temporarily protect its
new good residuals. Every remaining active source lies in $\downarrow I$.
Moreover, every newly supplied bad source lies in
$\downarrow I\setminus I$, by \eqref{sep:exclusion}. Hence an active
source-$i$ occurrence in $H_0$, for $i\in I$, must be one of the
unselected background occurrences of an actually used $X_i$. Other
inputs cannot supply such an active occurrence, since their active
sources lie below other, incomparable members of $I$. Each used input
therefore contributes at most $n_i-1$ active source-$i$ occurrences.

\paragraph{Elimination of active lower-source occurrences.}
Suppose that the current entire closed output $H$ has an active source
$q\in\downarrow I\setminus I$. Use the sets $C_q,J_q$ of
\eqref{sep:lower-frontier}.
The set $C_q$ is nonempty, and $q<i$ for each $i\in C_q$.
Every member of $I$ comparable with $q$ lies above $q$: the reverse
comparison, together with $q\le j$ for some $j\in I$, would contradict
antichainhood. Thus $J_q$ is an antichain, $|J_q|\le|I|$, and each
member of $I$ lies above a member of $J_q$.

Use the whole $H$ as the $q$ input, leaving active exactly its currently
active source-$q$ occurrences and adding a temporary mark to every other
currently active residual. Existing marks are retained. For each other
member $i$ of $J_q$, use a fresh complete copy of the original $X_i$,
with its original protection state. These inputs satisfy the theorem's
hypotheses for $J_q$. Their first induction parameter satisfies
\begin{equation}
 W(J_q)=W(I)-\sum_{i\in C_q}d(i)+d(q)<W(I).
 \label{sep:depth-drop}
\end{equation}
This strict decrease permits the recursive call for the current $q$,
regardless of the number of its active occurrences in $H$.

Substitute the complete current derivation of $H$ at each used $H$
leaf. On return, remove only the temporary marks just added to $H$.
Any remaining bad active occurrence is a descendant of an occurrence
temporarily protected for this call. The active parts of the other
control inputs have been eliminated; their inherited passive parts
remain passive. New unprotected residuals lie in $\Par(J_q)$ and hence
in $\Par(I)$. Each return therefore removes $q$ from the set of
active bad source types and introduces no new type into that set.
Passive occurrences of source $q$ may remain. Since the set of types
is finite, the successive lower-source calls terminate. Write $H_1$ for
the resulting output. Its active bad sources belong to $I$.

\paragraph{Counting in a closed unit.}
Each derivation just used satisfies the replacement hypotheses of
Lemma~\ref{sep:copy-history}: the smaller induction call preserves input marks, discharges its internal marks, and supplies both the output classification and the restriction of foci to $\downarrow J_q$.
The lemma therefore applies to $H_1$. In each unit containing an
active bad occurrence it gives one input index $i$ and the strict
multiplicity bound \eqref{sep:unit-drop}, independently of how many
copies of the complete derivation of $H$ were substituted.

\paragraph{Reduction within a closed unit.}
Choose a closed unit $U$ of $H_1$ containing a bad active occurrence,
and let $i$ be the input-family source just identified. Protect its
good residuals and retain its existing marks. Keep the antichain $I$
unchanged, replace $X_i$ by $U$, and use the original $X_j$ for $j\ne i$.
After protecting the good residuals, every active occurrence of $U$
has source $i$. The lower bound in \eqref{sep:unit-drop} supplies the
required active occurrence. The first parameter is unchanged, while
the upper bound gives
\[
                  n_i(U)+\sum_{j\ne i}n_j<\sum_{j\in I}n_j.
\]
The induction hypothesis supplies a finite separation derivation from
these inputs.

If it does not use $U$, its conclusion from the other original inputs
already has the classification required for the present call, and we
return that complete derivation. Otherwise write the current whole root
as $C\mid U$. Apply Lemma~\ref{sep:context}, with sufficiently fresh
labels, and substitute the already constructed complete proof of
$C\mid U$ at the resulting whole-input leaves. The additional complete
copies of $C$ contract to one, so every other unit is retained once.
The selected unit has been replaced by an output with no bad active
residuals after removal of the marks just added to its good residuals.
Process the finite list of remaining bad units of $H_1$ in this way.
No step adds a bad unit to the unprocessed background.

\paragraph{The recursive invariants.}
Remove the temporary marks introduced for good occurrences by this
call. Their sources remain in $\Par(I)$; every other output residual
is a copied descendant of an initially passive input occurrence. All
construction steps are legitimate complete-input derivations, so they
preserve nonemptiness, closure, and the decorated range.

The lower-source calls use frontiers $J_q\subseteq\downarrow I$ that
cover $I$ from below, and unit calls keep the frontier $I$. Thus all
elimination foci remain in $\downarrow I$. Moreover, a template in a
lower-source call cannot supply $s\ge i$ for an original $i$: choose
$a\in J_q$ with $a\le i$; then $a\le s$ contradicts the recursive
source-exclusion assertion. The initial extraction and the unit calls
satisfy the same exclusion directly. The bounds on used focus leaves
are inherited from $|J_q|\le|I|$ and the unchanged frontier in unit
calls.

Every recursive call strictly decreases the pair in
\eqref{sep:measure}: lower-source calls decrease its first coordinate,
and unit calls decrease its second coordinate at fixed first coordinate.
Between calls the two loops decrease, respectively, a finite source-type
support and a finite list of bad units. This proves termination and
completes the induction, including the case $|I|=1$.
\end{proof}

\begin{corollary}[Separation of provable branches]
\label{sep:corordinary}
Let $I\subseteq\mathcal N$ be a nonempty antichain, and let $B_i$,
$i\in I$, be nonempty closed hypersequents in the decorated range with
\[
 \supp_c(B_i)\subseteq\downarrow\{i\}\cup\Par(I),
 \qquad i\in\supp_c(B_i).
\]
There is a finite derivation from fresh complete copies of these inputs
to a closed nonempty $F$ in the decorated range with
$\supp_c(F)\subseteq\Par(I)$. If all $B_i$ have
hypothesis-free $\Om$ proofs, then so does $F$.
\end{corollary}
\begin{proof}
Protect the input residuals with source in $\Par(I)$ and apply
Theorem~\ref{sep:main}. Remove these initial marks at the end; their
descendants are still good. If the inputs are theorems, replace every
used fresh-copy hypothesis by a uniformly renamed copy of its complete
proof. This substitution preserves all rule instances and supplies
the required proof without hypotheses.
\end{proof}

\begin{remark}
The first coordinate of \eqref{sep:measure} can decrease without a change in antichain size. For instance, if $I=\{i,j\}$, $q<i$ and $q\parallel j$, then $J_q=\{q,j\}$ and $W(I)-W(J_q)=d(i)-d(q)>0$. Once all active lower-source occurrences have been eliminated, the remaining active bad occurrences come from unselected input background. Their multiplicities are bounded within each closed unit by Lemma~\ref{sep:copy-history}. An initially passive lower-source occurrence may remain passive throughout. The argument gives a finite
transformation; it does not provide a bound on proof size or require
the total number of current occurrences to decrease.
\end{remark}

\begin{example}[A shared lower source in two crossed communications]
\label{sep:two-source-example}
Let $A$ be a variable different from $p$. Write $P=p\Rightarrow p$ and
$S_{xy}=p_x\Rightarrow p_y$. The three source positions used below occur
in an ordinary cut-free proof. In each of two branches, apply COM to two
identity leaves $P$ so as to exchange their succedents, obtaining
$P\mid P$, and contract to $P$. Call the two premise foci of the next
COM $i$ and $j$. This COM again exchanges succedents. Contract its two
outputs $P\mid P$ to $P$, and use the survivor as the focus $q$ of a
last COM with $A\Rightarrow A$, giving $p\Rightarrow A\mid A\Rightarrow p$.
Thus $i\parallel j$ and $q<i,j$. The focus $q$ is the source of the
residue frozen when the third contraction is omitted; the contraction
node itself is not its source. All three source skeletons have one slot
on each side.

In the initial extraction on $I=\{i,j\}$ take the complete inputs
\[
 X_i=(S_{ab})_i\mid(S_{ba})_i,\qquad
 X_j=(S_{cd})_j\mid(S_{dc})_j ,
\]
with $a,b,c,d$ distinct; the outer subscripts are source certificates.
Each underlying closed input is obtained by COM from two numbered
identities. Select $S_{ab}$ and $S_{cd}$, respectively. Write
$L_x=p_x\Rightarrow A$ and $R_y=A\Rightarrow p_y$.
The crossing gives $S_{ad}\mid S_{cb}$. In the expanded proof, $S_{ad}$
continues to the last COM and $S_{cb}$ is frozen. Hence the whole output is
\[
 H_0=(S_{ba})_i\mid(S_{dc})_j\mid(S_{cb})_q\mid L_a\mid R_d .
\]
Its graph is one path: in order from $L_a$ to $R_d$, the edge labels
are $a,b,c,d$. The vertex $(S_{cb})_q$ joins the two input families.
It would be incorrect to assign this closed unit to either family yet.

Here $J_q=\{q\}$. Use the \emph{whole} $H_0$ at $q$, temporarily
protecting the $i$- and $j$-occurrences. The last COM with a fresh
$A\Rightarrow A$ now sends $S_{cb}$ to $L_c\mid R_b$, leaving all
other components as background. After the temporary marks are removed,
the two connected units of the result are
\[
 U_i=L_a\mid(S_{ba})_i\mid R_b,\qquad
 U_j=L_c\mid(S_{dc})_j\mid R_d .
\]
Their edge sets are $\{a,b\}$ and $\{c,d\}$, respectively. The sole
active source occurrence in $U_i$ is the untouched second occurrence
of $X_i$; the same holds for $U_j$ and $X_j$. Thus $n_i(U_i)=n_j(U_j)=1$,
whereas $n_i(X_i)=n_j(X_j)=2$.

One can also see the effect of copying on these same units. In the
closed-background extension of Lemma~\ref{sep:context}, take $U=U_i$
and $C=U_j$. A derivation using two fresh $U$ leaves can simply
juxtapose them by COM: select the terminal $L_a$ and its fresh counterpart, send the first focus intact to the first output and the second intact to the second output, and leave both certified $i$-occurrences in the background.
Extending this derivation yields $U\mid U'\mid C\mid C'$, then
$U\mid U'\mid C$ by strict contraction of the two closed background
copies. The two surviving $i$-occurrences have different copy histories
and lie in different units. This illustrates the per-unit estimate;
it is not an extra step required by the separation algorithm.
\end{example}

\section{Eliminating all sources and recovering density}\label{sec:global}

Let $M=\operatorname{Max}(\mathcal N)$ be the globally maximal source positions.

\begin{theorem}[A source-free terminal theorem]\label{glob:source-free}
The prepared proof yields a nonempty closed $\Om$ theorem $H$ whose components all have terminal certificates.
\end{theorem}
\begin{proof}
Call $A\subseteq M$ avoidable if some nonempty closed theorem $Q$ in the decorated range satisfies $\supp_c(Q)\subseteq\Par(A)$. The empty set is avoidable by the prepared root. Suppose that $M$ is not avoidable, and choose an inclusion-minimal nonavoidable subset $A$. For each $i\in A$, minimality supplies a complete proof of a closed $B_i$ whose sources are incomparable with every member of $A\setminus\{i\}$.

No source is strictly above $i$, by global maximality. If $B_i$ has no source at most $i$, it already avoids $A$, a contradiction. Otherwise choose its greatest occurring source $k_i\le i$; such a greatest element exists along the finite root-to-$i$ path. Every source of $B_i$ not at most $k_i$ belongs to $\Par(A)$; protect exactly those occurrences. All remaining active sources are at most $k_i$, and at least one has source $k_i$.

The set $K=\{k_i:i\in A\}$ is an antichain. Indeed, $k_i\le k_j\le j$ would contradict the fact that $B_i$ avoids $j$. It covers $A$ from below, so $\Par(K)\subseteq\Par(A)$. Theorem~\ref{sep:main} applies to the complete $B_i$ inputs with this protection. Its output sources are either protected descendants, already in $\Par(A)$, or belong to $\Par(K)$. Substitution of the fresh complete input proofs yields a theorem avoiding $A$, again a contradiction.

Thus $M$ is avoidable. Every source is at most a maximal source, whence $\Par(M)=\varnothing$. The resulting theorem has no residuals and therefore consists only of terminal components. If $\mathcal N=\varnothing$, use the prepared root itself.
\end{proof}

\begin{lemma}[Exact terminal recovery]\label{glob:recovery}
If $H$ is a nonempty closed terminal hypersequent in the decorated range, then
\[
                        D(H)\vdash_{\GIUL}D_0(G_0).
\]
\end{lemma}
\begin{proof}
Every terminal vertex has at most one marked slot. Thus every labelled closed unit consists of exactly one pair
\[
\Gamma_a,p_r\Rightarrow\Delta_a\mid\Pi_b\Rightarrow p_r,\Sigma_b.
\]
Its cycle rank is $1-2+1=0$, and its density component is
$\Gamma_a,\Pi_b\Rightarrow\Delta_a,\Sigma_b$.
A label-free unit is an isolated vertex, unchanged by $D$: it is either a component of $G'$ or a permitted constant-filled terminal.

Choose original indices $a_0,b_0$, which exist because $n,m\ge1$. For each constant-filled left terminal use the cut
\[
\frac{C\mid\Gamma_a,\top\Rightarrow\Delta_a\qquad
\overline{\Pi_{b_0}\Rightarrow\top,\Sigma_{b_0}}}
{C\mid\Gamma_a,\Pi_{b_0}\Rightarrow\Delta_a,\Sigma_{b_0}},
\]
where the second premise is a bound axiom. Dually, cut a terminal
$\Pi_b\Rightarrow\bot,\Sigma_b$ with the bound axiom
$\Gamma_{a_0},\bot\Rightarrow\Delta_{a_0}$.
Both operations retain the entire current background. They do not use internal weakening, and the chosen original terminal types need not still occur in $H$.

Each cut on a constant-filled terminal produces one cross-pair. At this point every surviving component occurs in $D_0(G_0)$, and at least one component survives. Apply external contraction to remove excess copies and external weakening to supply missing copies. Counting multiplicities by sequent also covers equal cross-pairs and coincidences with $G'$. This gives exactly~\eqref{eq:D0}.
\end{proof}

\begin{proof}[Proof of Theorem~\ref{thm:strong-intro}]
Prepare a cut-free proof of $G_0$ as in Proposition~\ref{pre:certificate}. Theorem~\ref{glob:source-free} gives a closed terminal theorem $H$. The local transformation gives $\GIUL\vdash D(H)$, and Lemma~\ref{glob:recovery} gives $\GIUL\vdash D_0(G_0)$.
\end{proof}

\begin{corollary}[Density elimination]\label{glob:density}
The ordinary density rule is theorem-admissible in $\GIUL$. Every finite proof without additional hypotheses in its density extension can be transformed into a $\GIUL$ proof of the same end-hypersequent.
\end{corollary}
\begin{proof}
The rule is the case $n=m=1$ of Theorem~\ref{thm:strong-intro}. Transform premise proofs first; replay an ordinary last rule, and replace a density step by strong-density admissibility. Induction on the finite proof tree removes all density occurrences.
\end{proof}

The source-free construction is effective. To replace the minimal-counterexample presentation by an algorithm, construct $Q_A$ by induction on $|A|$ for all $A\subseteq M$. At the step for $A$, use $B_i=Q_{A\setminus\{i\}}$, either returning a branch that already avoids $A$ or applying the separation procedure to the actual $k_i$. This uses only finite source inspections and the terminating procedure of Section~\ref{sep:section}; no test of nonprovability is involved. Cuts introduced by local density and recovery may be removed from the completed hypothesis-free target proof.

\section{Strong standard completeness}\label{sec:semantics}

Write $T\vdash_{\mathrm{IUL}}A$ for Hilbert derivability from formula assumptions in the sense of~\cite{MM2007}: a finite proof uses instances of the IUL axiom schemata, members of $T$ as given, modus ponens, and lattice adjunction (from $B,C$ infer $B\wedge C$). A hypothesis may be used more than once; uniform substitution does not turn a hypothesis into an axiom schema. This convention concerns formula proofs. Corollary~\ref{glob:density} concerns hypersequent proofs without hypothesis leaves.

Let $\mathcal V$ be the variety of bounded commutative semilinear residuated lattices
\[
 (A,\wedge,\vee,\odot,\to,t,f,\bot,\top)
\]
satisfying $(x\to f)\to f=x$. Here $t$ is the monoidal identity, $f$ is the dualizing constant, and $\bot,\top$ are the bounds; neither $f=t$ nor $t=\top$ is imposed. A standard IUL-chain is a member of $\mathcal V$ whose lattice reduct is the real unit interval with its usual order. Write $\operatorname{Std}(\mathcal V)$ for the class of these chains. A valuation $v$ designates a formula $B$ when $t\le v(B)$. For a class $\mathcal K$ of IUL-algebras, write $T\models_{\mathcal K}A$ if, in every member of $\mathcal K$, each valuation designating all members of $T$ also designates $A$.

For a chain, a sequent is interpreted by
$\bigodot v[\Gamma]\le\bigoplus v[\Delta]$, where
$\bigoplus v[\Delta]=\neg\bigodot_{B\in\Delta}\neg v(B)$ and an empty product is $t$. Thus the empty succedent denotes $f$, and a singleton succedent denotes its formula. A hypersequent is true when at least one component is true. We use the algebraic semantics and hypersequent completeness from~\cite{MM2007}.

\subsection{From theorem density to full-signature densification}

\begin{lemma}[Theorem density]\label{sem:theorem-density}
For $p\notin\Var(A,B,C)$,
\[
\mathcal V\models t\le(A\to p)\vee(p\to B)\vee C
\quad\Longrightarrow\quad
\mathcal V\models t\le(A\to B)\vee C.
\]
\end{lemma}
\begin{proof}
In a chain, finite joins are maxima and $t\le a\to b$ is equivalent to $a\le b$. Hence the premise gives validity of
$\Rightarrow C\mid A\Rightarrow p\mid p\Rightarrow B$.
Hypersequent completeness supplies its proof. Corollary~\ref{glob:density} gives a proof of $\Rightarrow C\mid A\Rightarrow B$. Soundness gives the conclusion on chains; semilinearity extends the inequality to $\mathcal V$.
\end{proof}

For commutative semilinear varieties, theorem density suffices for densifiability~\cite[Lemma~4]{MT2017}. We give the full-signature application explicitly. The local deduction property says that, if $T\models_{\mathcal V}D$, then finitely many $D_1,\ldots,D_k\in T$, with repetitions allowed, satisfy
\begin{equation}\label{sem:deduction}
\mathcal V\models t\le\delta\to D,
\qquad \delta=\bigodot_{j=1}^{k}(D_j\wedge t)\le t.
\end{equation}
The empty product is $t$. The filter--congruence proof of this property also applies to constant expansions: nullary operations impose no additional compatibility condition on congruences.

Suppose that $p$ occurs in none of $A,B,C$ or the formulas of $T$, and that
$T\models_{\mathcal V}(A\to p)\vee(p\to B)\vee C$.
Choose $\delta$ by~\eqref{sem:deduction}. Residuation, commutativity, and semilinearity give
\begin{align*}
\delta\to\big((A\to p)\vee(p\to B)\vee C\big)
={}&((\delta\odot A)\to p)\\
&\vee(p\to(\delta\to B))\vee(\delta\to C).
\end{align*}
With $E=A\to B$, Lemma~\ref{sem:theorem-density} gives the first inequality in
\[
\begin{aligned}
t &\le (\delta^2\to E)\vee(\delta\to C)\\
  &\le (\delta^2\to E)\vee(\delta^2\to C)
   =\delta^2\to(E\vee C).
\end{aligned}
\]
The second inequality uses $\delta^2\le\delta$. Distribution over this finite join holds in chains and hence throughout the semilinear variety. Every valuation satisfying $T$ has $\delta=t$. Therefore
\begin{equation}\label{sem:theory-density}
T\models_{\mathcal V}(A\to p)\vee(p\to B)\vee C
\quad\Longrightarrow\quad T\models_{\mathcal V}(A\to B)\vee C.
\end{equation}

\begin{lemma}[Countable densification]\label{sem:densification}
Every countable IUL-chain embeds, in the full signature, into a countable dense IUL-chain.
\end{lemma}
\begin{proof}
We spell out the gap-insertion argument of~\cite[Lemmas~2 and~4]{MT2017}. Let $L$ be a countable IUL-chain, fix $a>b$ in $L$, and choose a surjective evaluation $h:F_{\mathcal V}(Y)\to L$ from a countably generated free algebra. Put
\[
T_L=\{U\to V:h(U)\le h(V)\},\qquad
\Lambda_L=\{U\to V:h(U)>h(V)\}.
\]
The theory quotient of $F_{\mathcal V}(Y)$ imposes $(D\wedge t,t)$ for $D\in T_L$. Its universal property identifies $[U]\le[V]$ with $T_L\models U\to V$, so this quotient is isomorphic to $L$.

Choose terms $A,B$ for $a,b$ and a fresh generator $p$. For every finite nonempty $\Lambda_0\subseteq\Lambda_L$, the valuation $h$ refutes
$(A\to B)\vee\bigvee\Lambda_0$. By the contrapositive of~\eqref{sem:theory-density},
\begin{equation}\label{sem:gap}
T_L\not\models (A\to p)\vee(p\to B)\vee\bigvee\Lambda_0.
\end{equation}
Enumerate pairs of terms in $Y\cup\{p\}$. Starting with $T_L$, successively adjoin either $U\to V$ or $V\to U$, maintaining the nonentailment in~\eqref{sem:gap} with the current theory on the left, for every nonempty finite $\Lambda_0\subseteq\Lambda_L$. If both choices failed, take the union of the two finite witnessing sets. Every chain model of the current theory designates at least one of the two comparisons and would therefore designate the disjunction for this union. Subdirect representation by chains would give the same entailment over $\mathcal V$, contrary to the invariant. This choice proves existence; it requires no effective procedure for deciding semantic consequence.

Let $T^*$ be the union theory. It retains the invariant by the finitary character of consequence in $\mathcal V$. The quotient by $T^*$ is a countable chain, since every term pair was compared. Its canonical valuation designates a formula exactly when $T^*$ entails that formula. Hence for each nonempty finite $\Lambda_0\subseteq\Lambda_L$ the disjunction
\[
                (A\to p)\vee(p\to B)\vee\bigvee\Lambda_0
\]
is not designated under this valuation. Each disjunct is therefore below $t$. It follows that $[B]<[p]<[A]$; taking singletons $\Lambda_0$ shows that every old strict inequality is preserved. The induced homomorphism from $L$ is an order embedding. All free algebras and quotients are taken in the full signature, so it preserves $t,f,\bot,\top$ as well as the binary operations.

Perform these one-gap extensions successively for all pairs in a countable chain, and repeat this process countably many times. The increasing union is countable and remains in the variety. Any two distinct elements occur together at one stage and acquire an intermediate element later. Thus the union is dense. A trivial chain requires no insertion. Fresh generators can always be adjoined to the countable alphabet.
\end{proof}

The Lean proof of Lemma~\ref{sem:densification} uses a fair enumeration of formula pairs, including those involving newly introduced names. It inserts witnesses for strict inequalities and constructs the limiting chain from the theory of formulas designated at all sufficiently late stages.

\subsection{Completion and arbitrary theories}

\begin{lemma}[Standard embedding]\label{sem:embedding}
Every nontrivial countable IUL-chain embeds in the full signature into a standard IUL-chain.
\end{lemma}
\begin{proof}
By Lemma~\ref{sem:densification}, embed the given nontrivial chain in a countable dense bounded IUL-chain $D$. Its order is isomorphic to $\mathbb Q\cap[0,1]$, so its Dedekind--MacNeille completion $\overline D$ is order-isomorphic to $[0,1]$. By the involutive completion theorem of Gil-F\'erez, Spada, Tsinakis and Zhou~\cite[Corollary~4.6 in the 2017 author version]{GFSTZ2020}, $\overline D$ carries an involutive residuated-lattice structure. The inclusion preserves products, residuals and all existing meets and joins. The image of $f$ is the cyclic dualizing element of $\overline D$.

Identify $D$ with its image. Since $D$ is join-dense in $\overline D$ and residuation makes multiplication preserve arbitrary joins in each argument, the completed product satisfies
\[
x\odot y=\bigvee\{a\odot b:a,b\in D,\ a\le x,\ b\le y\}
\qquad (x,y\in\overline D),
\]
where the supremum is taken in $\overline D$. The formula is symmetric in $x,y$ because $D$ is commutative. Join-density also gives $t\odot x=x$, and the old endpoints are the endpoints of $\overline D$. Transporting this structure along the order isomorphism to $[0,1]$ gives the required full-signature embedding.
\end{proof}

\begin{theorem}[Strong standard completeness]\label{sem:standard}
In a countable propositional language, for every theory $T$ and formula $A$,
\[
T\vdash_{\mathrm{IUL}}A
\quad\Longleftrightarrow\quad
T\models_{\operatorname{Std}(\mathcal V)}A.
\]
\end{theorem}
\begin{proof}
Suppose that $T\models_{\mathcal V}A$. By~\eqref{sem:deduction} and theorem completeness~\cite{MM2007}, $\delta\to A$ is an IUL theorem for a finite product $\delta=\bigodot_{j=1}^{k}(D_j\wedge t)$ of truncated premises. The formula $t$ is a theorem. By lattice adjunction it follows from $T$ that $D_j\wedge t$ holds for each $j$. Product introduction is also available: $B\to(C\to B\odot C)$ is a theorem by residuation and theorem completeness, so two applications of modus ponens derive $B\odot C$ from $B,C$. Iteration derives $\delta$; when the product is empty, use $t$. A final modus ponens gives $T\vdash_{\mathrm{IUL}}A$.

Contrapositively, if $T\nvdash_{\mathrm{IUL}}A$, some valuation in a member of $\mathcal V$ designates every member of $T$ but not $A$. A factor in a subdirect chain representation witnesses the failure of $t\le v(A)$; every premise inequality survives in that same factor. Take the subalgebra generated by the values of all propositional variables and the signature constants. It is a countable nontrivial chain, and the valuation in it still refutes $A$ while designating every formula of $T$. Compose this valuation with the full-signature embedding of Lemma~\ref{sem:embedding}. The result is a standard countermodel to the original consequence. The other implication is soundness.
\end{proof}

The use of all variable values, rather than finitely many selected premises, is what allows arbitrary theories. This semantic argument does not extend density syntactically to arbitrary unchanged hypotheses containing its characteristic variable.

\section{Concluding remarks}\label{sec:conclusion}

The proof separates two reasons for progress. Eliminating a source strictly below a selected antichain decreases the sum of source depths, even when the antichain's cardinality stays unchanged. After all active lower-source occurrences have been eliminated, the active bad occurrences of each remaining bad closed unit trace to unselected occurrences of one initial input copy. The resulting injection gives the strict decrease in selected-source multiplicity for that unit. These two facts suffice for one induction on $\mathbb N^2$.

The construction does not require a normal form for strict contraction or a projection to an unproved subhypersequent. It preserves complete inputs throughout. The well-founded measure proves termination even when a recursive call duplicates a complete input proof. Bounding the number of such copies and the size of the resulting proofs remains an open quantitative question for this construction.

\clearpage
\section*{Declarations}

\paragraph{Formal verification and software availability.}
The supplementary project \path{IUL_Density_Lean_Verified.zip} contains the Lean~4.19.0 proofs of Theorem~\ref{thm:strong-intro}, Corollary~\ref{glob:density}, and Theorem~\ref{sem:standard}. It includes the separation theorem (Theorem~\ref{sep:main}) and the injection for arbitrary legal replacement sequences (Lemma~\ref{sep:copy-history}). The project README gives the build commands. The two \path{Audit.lean} files display the declarations and their axiom dependencies. The study uses no empirical datasets.

\paragraph{Use of generative AI.}
OpenAI ChatGPT assisted with the development and exposition of the simplified proof, literature checks, preparation of the \LaTeX\ manuscript, and the Lean formalization.


\begin{thebibliography}{10}

\bibitem{CM2008}
A.~Ciabattoni and G.~Metcalfe,
\emph{Density elimination},
Theoretical Computer Science \textbf{403}(2--3) (2008), 328--346.
\href{https://doi.org/10.1016/j.tcs.2008.05.019}{doi:10.1016/j.tcs.2008.05.019}.

\bibitem{GH2022}
N.~Galatos and R.~Hor\v{c}\'ik,
\emph{Densification via polynomials, languages, and frames},
Journal of Pure and Applied Algebra \textbf{226}(3) (2022), article 106852.
\href{https://doi.org/10.1016/j.jpaa.2021.106852}{doi:10.1016/j.jpaa.2021.106852}.

\bibitem{GFSTZ2020}
J.~Gil-F\'erez, L.~Spada, C.~Tsinakis and H.~Zhou,
\emph{Join-completions of partially ordered algebras},
Annals of Pure and Applied Logic \textbf{171}(10) (2020), article 102842.
\href{https://doi.org/10.1016/j.apal.2020.102842}{doi:10.1016/j.apal.2020.102842}.
Author version: \emph{Join-completions of ordered algebras},
\href{https://arxiv.org/abs/1708.04990v1}{arXiv:1708.04990v1} (2017).

\bibitem{Jenei2023}
S.~Jenei,
\emph{Involutive Uninorm Logic with Fixed Point enjoys finite strong standard completeness},
Archive for Mathematical Logic \textbf{62} (2023), 67--86.
\href{https://doi.org/10.1007/s00153-022-00839-1}{doi:10.1007/s00153-022-00839-1}.

\bibitem{Jenei2025}
S.~Jenei,
\emph{Densification in Classes of Involutive Commutative Residuated Lattices},
Studia Logica (2025).
\href{https://doi.org/10.1007/s11225-025-10190-0}{doi:10.1007/s11225-025-10190-0}.

\bibitem{MM2007}
G.~Metcalfe and F.~Montagna,
\emph{Substructural fuzzy logics},
The Journal of Symbolic Logic \textbf{72}(3) (2007), 834--864.
\href{https://doi.org/10.2178/jsl/1191333844}{doi:10.2178/jsl/1191333844}.

\bibitem{MT2017}
G.~Metcalfe and C.~Tsinakis,
\emph{Density revisited},
Soft Computing \textbf{21}(1) (2017), 175--189.
\href{https://doi.org/10.1007/s00500-016-2420-7}{doi:10.1007/s00500-016-2420-7}.

\bibitem{Wang2019}
S.~M.~Wang,
\emph{A Proof of the Standard Completeness for the Involutive Uninorm Logic},
Symmetry \textbf{11}(4) (2019), article 445.
\href{https://doi.org/10.3390/sym11040445}{doi:10.3390/sym11040445}.

\bibitem{Wang2026Cyclic}
S.~M.~Wang,
\emph{Strong Standard Completeness of a Hypersequent Calculus for Cyclic Involutive Residuated Lattices},
preprint, \href{https://arxiv.org/abs/2611.19940}{arXiv:2611.19940} (2026).

\bibitem{Wang2026Pseudo}
S.~M.~Wang,
\emph{Density elimination for weakly commutative pseudo-uninorm logic:
a correction and an explicit theory-level completeness proof},
preprint, \href{https://arxiv.org/abs/2611.31751}{arXiv:2611.31751} (2026).
\end{thebibliography}
\end{document}